%% file: main.tex
\documentclass[11pt]{article}
\usepackage{amsmath,amsthm,amssymb,amsfonts,amsbsy,mathtools,enumerate}
\usepackage{seqsplit}
\usepackage{tikz}
\usepackage{float}
\usepackage{graphicx}
\usepackage[mathlines]{lineno}
\usepackage{blkarray}
\usepackage{caption, subcaption}
\usepackage{nicematrix}
\usepackage[toc,page]{appendix}
\usepackage[hidelinks]{hyperref}
\usepackage{url}
\usepackage{tikz-cd}
\usetikzlibrary{patterns}
\usepackage{booktabs}
\newtheorem*{theorem*}{Theorem}
\theoremstyle{plain}
\theoremstyle{definition}
\newtheorem{theorem}{Theorem}[section]
\newtheorem{corollary}[theorem]{Corollary}

\newtheorem{lemma}[theorem]{Lemma}
\newtheorem{prop}[theorem]{Proposition}

\newtheorem{defn}[theorem]{Definition}
\newtheorem{rk}{Remark}

\newcommand{\Ga}{\ensuremath{\Gamma}}

\def\Gap{{\mathcal{GAP}}}

\def\Ga{{\Gamma}}

\def\Q{{\mathbb Q}}
\def\Z{{\mathbb Z}}
\def\N{{\mathbb N}}

\def\la{{\lambda}}
\newcommand\re{{\mathbb R}}

\usepackage{biblatex}
\begin{document}
\title{Gap Sets for the Spectra of Regular Graphs and Expanders \thanks{This is a preliminary version containing the main results and their complete proofs. A later version will include a more extensive exposition, further discussions of the results and their consequences, and several open problems.}}
\author{}
\author{Mutasim Mim}
\date{}
\maketitle

\begin{abstract}
    We introduce a general method for producing gaps in the spectra of regular graphs: replacing every vertex of a base $d$-regular graph with a copy of a fixed gadget graph yields intervals containing no eigenvalues of the resulting graph for all choices of base graphs simultaneously. This construction preserves expansion. As a consequence, we extend a theorem of Koll\'ar and Sarnak to expanders of arbitrary degree: for every $d \geq 3$, there are finitely many $d$-regular expander families whose gap sets cover $[-d,d)$.
\end{abstract}

\section{Introduction}
Koll\'ar and Sarnak \cite{KollarSarnak} define a gap set of a cubic family as an open set $O$ of $[-3,3]$ such that there is an infinite family of connected $3$-regular graphs (cubic graphs) whose adjacency eigenvalues are contained in $[-3,3]\setminus O.$ A gap set in $[-d,d)$ is an open set whose complement contains the spectra of an infinite family of $d$-regular graphs, and a set is said to be gapped (planar, expander) if it is contained in a gap set. By taking suitable finite abelian quotients of $\Z$-periodic graphs and an iterated triangle insertion process, they proved that every point $\xi \in [-3,3)$ is gapped by some cubic planar family, and they asked for similar results for $d$-regular graphs where $d>3$. The constructed graphs are non-expanders. It is implicit in the work of Zhang et al. (see \cite{zhang} and \cite{zhang2013-expansion}) that for every $d$, $[-d,-2) \cup (0,d-2)$ is a gap set for $d$-regular expanders, but it was not known what the gap intervals that intersect with $[-2,0] \cup [d-2,d]$, if any exist, look like. A more refined problem was formulated by Alex Gamburd: can cubic expanders have a gap around $0$? Alon and Wei \cite{alon-wei-2023} proved the complementary result that every $\xi \in [2\sqrt{d-1},d]$ is a limit point of the spectra of a $d$-regular family and they attributed this question to Peter Sarnak. Families of random regular graphs (see \cite{mckay-1981}) and Ramanujan graphs (see \cite{abert-glasner-virag}) have dense spectra in the Alon-Boppana interval $[-2\sqrt{d-1},2\sqrt{d-1}].$ For general expanders, it is natural to ask whether any given location in $[-d,d)$ is necessarily a limit point for the spectra. We prove that it is not. 
\begin{theorem*}
    For $d \geq 3$, there exists a finite set of $d$-regular expander families whose gap sets cover $[-d,d)$. For $d \geq 36$, there exists a pair of $d$-regular expander families whose gap sets cover $[-d,d)$.
\end{theorem*}

\subsection{Organization of the paper}
In Section \ref{section:notation-and-terminology}, we introduce some notations and terminology used throughout the paper. In Section \ref{section:construction}, we introduce the vertex replacement operation. In Section \ref{section:perservation-of-expansion}, we give a combinatorial proof that this operation preserves expansion. In Section \ref{section:spectral-analysis}, we present several obstruction results on the resulting graph's spectrum based on the structure of the replacement gadget and demonstrate how to use these obstructions to obtain gap intervals for expander families in Section \ref{section:uniform-gap-sets-for-expanders}. In Section \ref{section:every-point-expander-gapped}, we apply these results to prove the headline claim.

\section{Notations and terminology} \label{section:notation-and-terminology}
A graph will refer to a finite, simple (no loops or multiple edges), and undirected graph. A cubic graph refers to a connected, $3$-regular graph. For any graph $G$ and a vertex $v$ of $G$, we denote $E^G_v,$ or simply $E_v$ if $G$ is understood, to be the set of edges in $G$ incident with $v$. The spectrum of a graph $G$ will refer to the set of the eigenvalues of its adjacency matrix, denoted $A_G,$ and we will write $\sigma(G)$ or $\sigma(A_G)$ to denote the spectrum of $G.$

A $d$-gadget will refer to a connected graph $H$ with the property that $H$ has exactly $d$ vertices of degree $d-1$ (called the set of port vertices of $H$), and all remaining vertices of $H$ have degree $d$ (called the internal vertices of $H$). We will denote by $P$ the set of port vertices of $H$ by $P$.

If $G$ is an arbitrary graph and $X, Y \subset V(G),$ then $E_G(X,Y)$ denotes the set of edges with on endpoint in $X$ and the other endpoint in $Y$. We denote by $e_G(X,Y)$ the number of such edges, with the edges with both endpoints in $X \cap Y$ being counted twice. We will write $E(X,Y)$ for $E_G(X,Y)$ and $e(X,Y)$ for $e_G(X,Y)$ when $G$ is clear from the context.

If $G$ is any graph and $S \subset V(G)$, then $G[S]$ denotes the induced subgraph of $G$ on the vertex set $S.$

We extend the definition of the gap set of an infinite family of $d$-regular graphs of \cite{KollarSarnak} as follows.

\begin{defn}[Gap sets]
    If $\mathcal{G}=(G_n)_{n=1}^{\infty}$ is any family of $d$-regular graphs, we define the gap set of $\mathcal{G}$ as:
    \begin{gather*}
        \Gap(\mathcal{G})= [-d,d] \setminus \overline{\bigcup_{n \in \N}\sigma(G_n)}.
    \end{gather*}
\end{defn}

\subsection{Expander and Ramanujan families}

For any graph $G$ on $n$ vertices, we will denote by $\la_1(G) \geq \la_2(G) \geq \cdots \geq \la_n(G)$ the adjacency eigenvalues of $G$. If $G$ is $d$-regular, then $\la_1(G)=d$, and furthermore, if $G$ is connected, then $\la_2(G)<d.$ For a $d$-regular graph $G$, the quantity $d-\la_2(G)$ is called the spectral gap of $G$.


\begin{defn}
    A family $(G_n)_{n=1}^{\infty}$ of $d$-regular graphs is said to be a $d$-regular expander family, or simply, an expander of degree $d$, if $\sup_{n}|V(G_n)|=\infty,$ and there is a $\delta > 0$ such that $\inf_{n \in \N} (d-\lambda_2(G_n)) \geq \delta.$
\end{defn}

\begin{defn}[Definition 0.9.9, \cite{davidoffsarnakvalette}]
    A $d$-regular connected graph is said to be a Ramanujan graph if
    \begin{gather*}
        \max_{i : |\la_i(G)| \ne d} |\la_i(G)| \leq 2 \sqrt{d-1}.
    \end{gather*}
    Equivalently, a $d$-regular connected graph is a Ramanujan graph if
    \begin{gather*}
        \sigma(G) \subset [-2\sqrt{d-1}, 2\sqrt{d-1}] \cup \{-d, d\}.
    \end{gather*}
    We will call an expander family $(G_n)_{n=1}^{\infty}$ of degree $d$ a Ramanujan family of degree $d$, or a $d$-regular Ramanujan family, if $G_n$ is a Ramanujan graph for each $n.$
\end{defn}

\section{Construction} \label{section:construction}

In this section, we describe the main construction. Informally, we replace every vertex of a base $d$-regular graph $G$ with a copy of a fixed gadget graph $H$, and add edges between pairs of port vertices from different copies of $H$ so that the resulting graph is $d$-regular.

\begin{defn}
    A $d$-gadget will refer to a connected graph $H$ with the property that $H$ has exactly $d$ vertices of degree $d-1$ (called the set of port vertices of $H$), and all remaining vertices of $H$ have degree $d$ (called the internal vertices of $H$). We will denote by $P$ the set of port vertices of $H$.
\end{defn}

For a vertex $v$ of a graph $G$, we denote by $E_v^G$ or $E_v$ the set of edges in $G$ incident with $v$.

\begin{defn}
    Let $G$ be a connected $d$-regular graph and $H$ be a $d$-gadget with the set of port vertices $P=\{p_1,\cdots,p_d\}$. Let $\phi_v: E^G_v \to \{1,\cdots,d\}$ be a bijection for $v \in V(G)$ and $\phi=\{\phi_v : v \in V(G)\}.$ We define the vertex replacement graph $\Gamma=\Gamma_{G,H,\phi}$ of the triple $(G,H,\phi)$ to be the graph with:
    \begin{gather*}
        V(\Gamma) = V(G) \times V(H),\\
        E(\Gamma)=\{\{(v,x), (v,y)\} : v \in V(G),\  x,y \in V(H), x \sim_H y\} \cup\\
        \bigcup_{e \in E(G) \text{ (let } e=\{u,v\})} \{(u, p_{\phi_u(e)}), (v, p_{\phi_v(e)})\}.
    \end{gather*}
    If $v \in V(G),$ we will denote the induced subgraph of $\Gamma$ on the vertex set $\{v\} \times V(H)$ by $H_v$, and write $v \times V(H)$ for $V(H_v).$
\end{defn}

For the rest of this write-up, let $G$, $H$, $\phi$, $\Gamma=\Gamma_{G,H,\phi}$ be as defined above. Let $|V(G)|=n,$ $|V(H)|=m.$ Then $\Ga_{G,H,\phi}$ is a connected $d$-regular graph on $mn$ vertices. We also note that if $X, Y \subset V(G)$ and $X \cap Y = \emptyset$, then, $e_{\Gamma}(X \times V(H),Y \times V(H) ) = e_G(X,Y) \leq d \min\{|X|, |Y|\}$.


\section{Preservation of expansion} \label{section:perservation-of-expansion}

In this section, we prove that the vertex replacement of every graph in an expander family with any fixed gadget produces an expander family. We recall the well-known equivalence (see \cite[Theorem 4.11]{hoorylinialwigderson}) of Dodziuk, Alon-Milman, Alon:

\begin{lemma} \label{lemma:expander-two-definitions-equivalance}
    Let $\mathcal{G}=(G_n)_{n \in \N}$ be a sequence of $d$-regular graphs such that $\sup_n |V(G_n)|=\infty$. Then,
    $\mathcal{G}$ is an expander family if and only if $\inf_n h(G_n) > 0$,
\end{lemma}
where $h(G)$ is the edge-expansion of $G$: $h(G) = \min_{S \subset V(G), \ 0 < |S| \leq \frac{|V(G)|}{2}} \frac{|\partial(S)|}{|S|}.$
We now present the main theorem of this section.

\begin{theorem} \label{thm:expansion-preservation}
    Let $G,H,\phi,\Gamma=\Gamma_{G,H, \phi}$ be as above. Then,
    \begin{gather*}
        h(\Gamma) \geq \frac{h(G)}{m(h(G)+d+1)} \geq \frac{h(G)}{(2d+1)m}.
    \end{gather*}
\end{theorem}

\begin{proof}
    Denote $h=h(G) > 0.$ Let $S \subset V(\Gamma)$ such that $0 < |S| \leq \frac{|V(\Gamma)|}{2}=\frac{mn}{2}$, and $\frac{|\partial(S)|}{|S|}=h(\Ga).$ Denote
    \begin{gather*}
        A_1 = \{v \in V(G) : v \times V(H) \subset S\}, \quad A_3 = \{v \in V(G) : v \times V(H) \subset S^c\},\\
        A_2 = \{v \in V(G) : v \times V(H) \cap S \ne \emptyset \text{ and }  v \times V(H) \cap S^c \ne \emptyset \}.
    \end{gather*}

    We will obtain upper bounds for $|A_1|$ and $|A_2|$ in terms of $|S|$ and $|\partial(S)|.$ Since $H$ is connected and $H_v \cong H$ for each $v \in V(G),$ in particular, each $H_v$ with $v \in A_2$ contains an edge, say $e_v$, of $\partial(S),$ and if $u,v \in A_2, u \ne v,$ then $e_u \ne e_v.$ Thus, $|A_2| \leq |\partial(S)|.$

    We now obtain an upper bound on $|A_1|$. For $i, j \in \{1,2,3\},$ denote $S_{i,j}=|\partial(S) \cap E_{\Ga}(A_i \times V(H),\, A_j \times V(H))|$. By the definition, $S_{1,3}=e_{\Ga}(A_1 \times V(H),\, A_3 \times V(H))$. On the other hand,
    \begin{gather*}
        |\partial(S)^c \cap E_{\Ga}(A_1 \times V(H),\, A_2 \times V(H))| \leq |E_{\Ga}(A_1 \times V(H),\, A_2 \times V(H))|\leq d|A_2|.
    \end{gather*}
    Thus, using the observation that $|A_1| \leq \frac{|V(G)|}{2}$ we have:
    \begin{align*}
        |\partial(S)| &= \geq S_{1,2} + S_{1,3}\\
        &=e_{\Ga}(A_1 \times V(H), A_2 \times V(H)) - |\partial(S)^c \cap E_{\Ga}(A_1 \times V(H),\, A_2 \times V(H))|+ |E_{\Ga}(A_1 \times V(H),\, A_3 \times V(H))|\\
        &\geq e_G(A_1, A_2) - d|A_2|+e_G(A_1,A_3)= e_G(A_1, A_1^c)-d|A_2| \geq h(G)|A_1|-d|\partial(S)|,
    \end{align*}
    implying $|A_1| \leq \frac{(d+1)|\partial(S)|}{h(G)}.$
    By combining the two upper bounds, we obtain:
    \begin{gather*}
        h(\Ga)=\frac{|\partial(S)|}{|S|} \geq \frac{|\partial(S)|}{m(|A_1|+|A_2|)} \geq \frac{|\partial(S)|}{m \left( \frac{(d+1)|\partial(S)|}{h(G)} + |\partial(S)| \right)} = \frac{h(G)}{m(d+1+h(G))} \geq \frac{h(G)}{m(2d+1)},
    \end{gather*}
    using the fact that $h(G) \leq d.$ This completes the proof of the theorem.
\end{proof}

As an immediate corollary of Theorem \ref{thm:expansion-preservation} and Lemma \ref{lemma:expander-two-definitions-equivalance}, we have the following.

\begin{corollary}
    Let $\mathcal{G}=(G_n)_{n=1}^{\infty}$ be an expander family of degree $d$, and $H$ a fixed $d$-gadget. For $n \in \N,$ let $\phi_n=\{(\phi_n)_v : v \in V(G_n)\}$ be a set of bijections with $(\phi_n)_v : E^{G_n}_v \to \{1,\cdots,d\}.$ Then, $(\Gamma_{G_n, H, \phi_n})_{n=1}^{\infty}$ is an expander family of degree $d$. 
\end{corollary}

\section{Spectral Analysis} \label{section:spectral-analysis}

Let $G, H, \phi, \Gamma=\Gamma_{G,H,\phi}$ be as defined in the previous section. We will denote by $A$ and $A_{\Gamma}$ the adjacency matrix of $H$ and $\Gamma,$ respectively. The size of various identity matrices $I$ will be inferred from the context. Denote by $I_P$ the $m \times m$ matrix with rows and columns indexed by $V(H),$ $(I_P)_{p_i,p_i}=1,i=1,\cdots,d,$ and all other entries of $I_P$ are $0.$ Let $B$ denote the $(dn) \times (mn)$ matrix with its rows indexed by $V(G) \times P$, columns indexed by $V(\Gamma),$ and $B_{((v,p_i), (v,p_i))}=1$ for $v \in V(G), i=1,\cdots,d$ and all other entries $0$. For arbitrary real symmetric matrix $M$, we will denote by $\sigma(M)$ the set of eigenvalues of $M$. In this section, $\|T\|$ and $\|T\|_{\text{HS}}$ will denote the operator norm and the Hilbert-Schmidt norms of a linear operator (or a matrix), respectively.





\subsection{Construction of gap sets}
\begin{prop}
    The adjacency matrix $A_{\Gamma}$ has the following form:
    \begin{gather*}
        A_{\Gamma} = I_n \otimes A + Q,
    \end{gather*}
    where $Q$ is the adjacency matrix of the subgraph of $\Gamma$ on vertex set $V(\Gamma)$ and edge set $\{\{(u, p_{\phi_u(e)}), (v,p_{\phi_v(e)})\}: e =\{u,v\} \in E(G)\}$.
\end{prop}

In particular, $Q$ is the adjacency matrix of a matching.

\begin{defn}
    Let $\la \not \in \sigma(A).$ We will denote by $M(\la)$ the $d \times d$ principal submatrix of $(\la-A)^{-1}$ indexed by the (port) vertices in $P$.
\end{defn}


\begin{prop}
    The matrices $B,Q,$ and $M$ satisfy the following:
    \begin{gather*}
         \|Q\|=\|BQB^T\|=1, \quad B^TBQ=Q=QB^TB,\quad B(I_n \otimes (\la-A)^{-1})B^T = I_n \otimes M(\la).
    \end{gather*}
\end{prop}

\begin{prop} \label{prop:criterion-plus}
    Let $\xi \in [-d,d)$ be such that $|\xi-\la|>1$ for every $\la \in \sigma(A)$. Then, $\xi \not \in \sigma(A_{\Ga}).$ Consequently, if $[a,b]$ is a nonempty interval and $\sigma(A) \cap [a-1, b+1] = \emptyset$, then $\sigma(A_{\Ga}) \cap [a,b]=\emptyset$.
\end{prop}

\begin{proof}
    It suffices to prove the first statement, since the second statement follows from the first statement. Since $Q^2$ is the projection on the coordinates indexed by the port vertices, we have $\sigma(Q) \subset \{0,-1,1\}.$ By Weyl's inequality, for $i=1, \cdots, mn$:
    \begin{gather*}
        |\lambda_i(A_{\Ga})-\la_i(I \otimes A)| \leq \|Q\|=1\\ \implies \la_i(A_{\Ga}) \in [-1+\la_i(I \otimes A),\, 1+\la_i(I \otimes A)]=[-1+\la_j(A),\, 1+\la_j(A)],
    \end{gather*}
    for some index $j$. Thus, if $\zeta \in \sigma(A_{\Ga})$, then there exists an index $i$ such that $|\zeta-\la_i(A)| \leq 1$. This proves the first statement.
\end{proof}

\begin{prop}
    Let $\la \not \in \sigma(A).$ Then,
    \begin{gather*}
        \la \in \sigma(A_{\Ga}) \iff 1 \in \sigma( (I_n \otimes M(\la)) BQB^T). 
    \end{gather*}
    Consequently, if $\la \not \in \sigma(A)$ and $\|M(\la)\| < 1,$ then, $\la \not \in \sigma(A_{\Ga}).$
\end{prop}

\begin{proof}
    We have: $\la \in \sigma(A_{\Ga})$ if and only if there is $0 \ne x \in \re^{V(\Ga)}$ such that 
    \begin{gather*}
        A_{\Ga}x=(I \otimes A)x + Qx= \la x \iff (\la-(I \otimes A))^{-1}Qx = x \iff (I \otimes (\la-A)^{-1})Qx = x,
    \end{gather*}
    or, $1 \in \sigma(I \otimes (\la-A)^{-1})Q).$ Furthermore, 
    \begin{gather*}
        1 \in \sigma((I \otimes (\la-A)^{-1})Q)=\sigma((I \otimes (\la-A)^{-1})B^TBQB^TB)\\
        \iff 1 \in \sigma((B \cdot (I \otimes (\la-A)^{-1}) \cdot B^T) \cdot BQB^T)
        \iff 1 \in \sigma((I_n \otimes M(\la)) \cdot BQB^T),
    \end{gather*}
    where the first equivalence follows from the general fact that the nonzero part of the spectra of $UV$ and $VU$ are the same for any two rectangular matrices $U,V$ for which the products are defined. This completes the proof of the proposition.
\end{proof}

That is, the certificates $\la \not \in \sigma(A)$, $\|M(\la)\|<1$ only use the structure of $H$, and any set on which these two conditions hold is a gap set for the spectra of $\Gamma_{G,H,\phi}$ for every $G$ and $\phi.$ This observation already allows us to rule out a finite number of values of $\la$ as possible eigenvalues of $\Gamma$ by directly checking the two hypotheses. We now upgrade this method to be applicable to certain intervals instead of single values of $\la.$

\begin{defn}
    Let $H$ be a $d$-gadget. We define
    \begin{gather*}
        U_H = \sigma(A) \cup \{\la \in [-d,d] \setminus \sigma(A) : \|M(\la)\| = 1\}.
    \end{gather*}
\end{defn}

The following lemma and its corollary show that for a fixed $H$, the set $U_H$ is finite.

\begin{lemma} \label{lemma:m-to-a-eigenvalue}
    Let $\la \not \in \sigma(A)$ and $a \ne 0.$ Then,
    \begin{gather*}
        a \in \sigma(M(\la)) \implies \la \in \sigma\left(A + \frac{1}{a}I_P\right).
    \end{gather*}
\end{lemma}

\begin{proof}
    Denote $M=M(\la).$ For $y \in \re^{P},$ denote by $\tilde{y} \in \re^{V(H)}$ the vector obtained by adding $0$-coordinates corresponding to the $V(H) \setminus P$ vertices. Assume that $a \in \sigma(M(\la)),$ so there is a $y \ne 0$ such that $My=ay.$ Let $z=(\la-A)^{-1}\tilde{y} \ne 0.$ We observe two relations:
    \begin{gather*}
        (\la-A)z=(\la-A)(\la-A)^{-1}\tilde{y}=\tilde{y}, \text{ and, }
        \frac{1}{a}I_Pz=\frac{1}{a}I_P (\la-A)^{-1}\tilde{y}=\frac{1}{a}\widetilde{My}=\frac{1}{a}a\Tilde{y}=\tilde{y}.
    \end{gather*}
    Thus, $(\la -A - \frac{1}{a}I_P)z = 0$ and so, $\la \in \sigma \left(A + \frac{1}{a}I_P \right)$.
\end{proof}

\begin{corollary}
    Let $\la \not \in \sigma(A).$ Then
    \begin{gather*}
        \|M(\la)\|=1 \implies \la \in (\sigma\left(A+I_P\right) \cup \sigma\left(A-I_P\right))
    \end{gather*}
    Consequently, $U_H$ is a subset of the set of roots of the integer polynomial $\chi_A(x) \chi_{A+I_P}(x) \chi_{A-I_P}(x).$
\end{corollary}

\begin{proof}
    Since $M(\la)$ is real symmetric,
    \begin{gather*}
        \|M(\la)\| = \max\{ |a| : a \in \sigma(M(\la))\}. 
    \end{gather*}
    Thus,
    \begin{gather*}
        \|M(\la)\|=1 \implies 1 \in \sigma(M(\la)) \text{ or } -1 \in \sigma(M(\la)) \implies \la \in \sigma(A+I_P) \cup \sigma(A-I_P),
    \end{gather*}
    by the previous lemma.
\end{proof}

\subsection{Main theorems}

We are now ready to state the main theorem of this section.

\begin{theorem} \label{thm:original-gap-interval-criterion}
    Let $G,H,\phi,\Gamma=\Gamma_{G,H,\phi},$ and $U_H$ be as defined above. Then $U_H$ is finite, and $[-d,d] \setminus U_H$ is a disjoint union of a finite number of open intervals in $[-d,d].$ Let $I$ be one of these intervals and $\la \in I.$ Then $M(\la)$ is defined, and if $\|M(\la)\|<1$, then $\|M(\xi)\|<1$ for every $\xi \in I.$ Consequently, under these hypotheses, $\sigma(A_{\Ga}) \cap I = \emptyset$.
\end{theorem}

\begin{proof}
    Denote $J = [-d,d] \setminus U_H.$ By previous discussions, $U_H$ is a subset of the set of roots of the integer polynomial $p(x)=\chi_A(x)\chi_{A+I_P}(x)\chi_{A-I_P}(x)$, which are necessarily real since the matrices $A, A+I_P,$ and $A-I_P$ are real symmetric. Hence $U_H$ is finite, and $J$ is a disjoint union of finitely many intervals open in $[-d,d].$ By definition, $M(\la)$ is defined on $J \supset I.$ To prove the remaining statements, we will establish that the function $f:J \to [0, \infty)$ defined by $f(\la)=\|M(\la)\|$ is continuous.

    The map $\lambda \mapsto (\la -A)^{-1}$ is continuous since the entries of $(x -A)^{-1}$ are rational functions in $x$ with poles contained in $\sigma(A).$ Since all norms on a finite dimensional normed space are equivalent, we conclude that composition map
    \begin{gather*}
        (\re^{m \times m}, \|\cdot \|) \to (\re^{m \times m}, \|\cdot \|_{\text{HS}}) \to (\re^{d \times d}, \|\cdot \|_{\text{HS}}) \to (\re^{d \times d}, \|\cdot \|) \to \re,\\
        S \mapsto S \mapsto S_P \mapsto S_P \mapsto \|S_P\|,
    \end{gather*}
    is continuous, where $S_P$ denotes the principal submatrix of $S$ consisting of the rows and columns indexed by elements in $P$. Thus, the composition function $(S \mapsto \|S_P\|) \circ (\la \mapsto (\la-A)^{-1}) = \la \mapsto \|M(\la)\|$ is also continuous, as needed. Since $\|M(\la)\| \ne 1$ for every $\la \in J,$ by the intermediate value theorem, we conclude that if $\|M(\xi)\|<1$ for some $\xi \in J,$ then $\|M(\zeta)\|<1$ for every $\zeta$ in the connected component of $J$ containing $\xi.$ That is, $\|M\|<1$ on $I.$ By previous discussions, $\xi \not \in \sigma(A_{\Ga})$ for every $\xi \in I.$ This completes the proof.
\end{proof}

\begin{corollary} \label{cor:applied-corollay-norm}
    Let $G,H,\phi,\Ga=\Ga_{G,H,\phi}$ be defined as above. Let $a,b,q \in \re$, $-d \leq a < q < b < d$ such that:
    \begin{enumerate}
        \item the integer polynomial $p(x)=\chi_A(x)\chi_{A+I_P}(x)\chi_{A-I_P}(x)$ has no zeros in the interval $[a,b],$ and
        \item both $I+M(q)$ and $I-M(q)$ are positive definite.
    \end{enumerate}
    Then,
    \begin{gather*}
        \sigma(A_{\Ga}) \cap [a,b] = \emptyset.
    \end{gather*}
\end{corollary}

\begin{rk}
    For give $\Ga_{G, H, \cdot}$, interval $[a,b]$ with $a,b,q \in \Q$ and $q \in [a,b]$, we may verify both conditions in Corollary \ref{cor:applied-corollay-norm} using exact rational arithmetic without any eigenvalue approximation.
\end{rk}

\begin{defn}
    Let $d \geq 3$, $H$ a $d$-gadget, $a,b, q \in Q$, and $a < q < b$. We will say that the gadget-point pair \textit{certifies} the gap interval $[a,b]$ if: the polynomial $\chi_{A_H}(x)\chi_{A_H+I_P}(x)\chi_{A_H-I_P}(x)$ has no roots in $[a,b]$, and both the matrices $I+M(q)$ and $I-M(q)$ are positive definite.
\end{defn}

\section{Uniform Gap Intervals for Expanders} \label{section:uniform-gap-sets-for-expanders}
\begin{theorem}\label{thm:gap-interval-for-expander}
    Let $(G_n)_{n=1}^{\infty}$ be an expander family of degree $d \geq 3$. Let $H$ be a $d$-gadget and $[a-\delta,b+\delta] \subset [-d,d] \setminus U_H$ be a nonempty closed interval for some $\delta> 0$ such that $\|M(\la)\| < 1$ for some $\la \in [a-\delta,b+\delta].$ Denote $\Ga_n=\Ga_{G_n,H,\phi_n}$ for some choice of $\phi_n, n\in \N.$ Then, $(\Ga_n)_{n=1}^{\infty}$ is an expander family of degree $d$ such that 
    \begin{gather*}
        \overline{\bigcup_{n=1}^{\infty} \sigma(\Ga_n)} \cap [a,b] = \emptyset.
    \end{gather*}
    Furthermore, if the hypothesis holds for an interval of the form $[-d,b+\delta]$ for some $\delta >0,$ then the conclusion holds for the interval $[-d,b].$
\end{theorem}

\begin{proof}
    The Theorem follows by Theorem \ref{thm:expansion-preservation} and Theorem \ref{thm:original-gap-interval-criterion}.
\end{proof}

\begin{corollary} \label{cor:main-applied-corollary}
    Let $d \geq 3$, and $a_i, b_i, q_i \in \Q$, $a_i < q_i < b_i$, $i=1,\cdots,t$ be such that:
    \begin{enumerate}
        \item $a_1=-d$, $b_t > 2\sqrt{d-1},$
        \item $a_{i-1} < a_i < b_{i-1} < b_i, i=2,\cdots, t$. 
    \end{enumerate}
    Suppose, $H_i$ is a $d$-gadget such that the gadget-point pair $(H_i,q_i)$ certifies the interval $I_i:=[a_i,b_i]$, $i=1,\cdots,t$. If $(G_n)_{n\in \N}$ is any $d$-regular expandar and $(G_n')_{n \in \N}$ is any $d$-regular Ramanujan family, then
    \begin{gather*}
        \bigcup_{i=1}^t \Gap( (\Ga_{G_n,H_i, \phi_{i,n}})_{n \in \N} ) \cup \Gap( (G_n')_{n \in \N} ) = [-d,d),
    \end{gather*}
    for every choice of $\phi_{i,n}$. In particular, every point $\xi \in [-d,d)$ is gapped by at least one of the $(t+1)$ expander families listed above.
\end{corollary}

\begin{proof}
    The Corollary follows by Theorem \ref{thm:expansion-preservation}, the definition of gap-interval certification, and Corollary \ref{cor:applied-corollay-norm}.
\end{proof}

\begin{rk} \label{rk:computer-verification}
    For a given gadget $H$, interval $[a,b]$ with $a,b,q \in \Q$ and $q \in [a,b]$, we may verify that $[a,b] \subset [-d,d]\setminus U_H$ and that the conditions in Theorem \ref{thm:gap-interval-for-expander} or in Corollary \ref{cor:main-applied-corollary} hold using exact rational arithmetic, i.e., without any eigenvalue approximations. For instance, $[a,b] \subset U_H^c$ is implied by the (stronger) assertion that $[a,b]$ does not contain any root of the integer polynomial $\chi_{A}(x)\chi_{A+I_P}(x)\chi_{A-I_P}(x)$ by Sturm's theorem. The positive definiteness of $I \pm M(q)$ can be verified by checking that each leading principal minor of $I \pm M(q)$ is positive (Sylvester's theorem).
\end{rk}

\begin{theorem}[spectral condition]
    Let $(G_n)_{n=1}^{\infty}$ be an expander family of degree $d \geq 3$. Let $H$ be a $d$-gadget and let $[a-\delta,b+\delta]$ be a nonempty closed interval for some $\delta>0$ such that $\sigma(H) \cap [a-\delta-1,b+\delta+1] =\emptyset.$ Denote $\Ga_n=\Ga_{G_n,H,\phi_n}$ for some choice of $\phi_n, n\in \N.$ Then, $(\Ga_n)_{n=1}^{\infty}$ is an expander family of degree $d$ such that 
    \begin{gather*}
        \overline{\bigcup_{n=1}^{\infty} \sigma(\Ga_n)} \cap [a,b] = \emptyset.
    \end{gather*}
\end{theorem}

\begin{proof}
    The theorem follows by Theorem \ref{thm:expansion-preservation} and Proposition \ref{prop:criterion-plus}.
\end{proof}

\section{Every Point is Expander-Gapped} \label{section:every-point-expander-gapped}

In this section, we prove the following theorem.


\begin{theorem}
    For $d \geq 3$, there exists a finite set of $d$-regular expander families whose gap sets cover $[-d,d)$. For $d \geq 36$, there exists a pair of $d$-regular expander families whose gap sets cover $[-d,d)$.
\end{theorem}

The theorem follows by Theorems \ref{thm:expander-families-gap-whole-interval-d-3}, \ref{thm:expander-families-gap-whole-interval-d-4-7}, \ref{thm:expander-families-gap-whole-interval-d-8-35}, and \ref{thm:expander-families-gap-whole-interval-d-36-infinity}.

\subsection{The Cubic Case}\label{section:cubic-expanders}

\begin{theorem} \label{thm:expander-families-gap-whole-interval-d-3}
    There exist three $3$-gadgets $H_{i},i=1,2,3,$ such that if $(G_n)_{n \in \N}$ is any $3$-regular expander family and $\mathcal{G}_0$ is any $3$-regular Ramanujan family, and
    \begin{gather*}
        \mathcal{G}_{i}=(\Ga_{G_n, H_{i},\phi_{n,i}})_{n \in \N}, \quad i=1,2,3
    \end{gather*}
    for some choices of the bijections $\{\phi_{n,i}\}$, then $\mathcal{G}_{i},i=1,2,3,$ and $\mathcal{G}_0$ are four $3$-regular expander families such that:
    \begin{gather*}
        \bigcup_{i=0}^3\Gap(\mathcal{G}_{i}) = [-3,3).
    \end{gather*}
\end{theorem}

\begin{proof}
It suffices to provide intervals $[a_i,b_i]$ with rational endpoints, rational $q_i \in [a_i,b_i]$, and gadget $H_i,$ $i=1,\cdots, 9$ (uses three distinct gadgets) that satisfy the hypotheses of Theorem \ref{thm:gap-interval-for-expander}. The nine intervals cover $[-3,\frac{17}{6}]$ and $\frac{17}{6}>2\sqrt{2}.$ The top gap $(2\sqrt{2}, 3)$ is gapped by any cubic Ramanujan family (which exist by \cite{chiu}). The data appears in Figure \ref{fig:d3-2}, which we verified through exact rational arithmetic, as stated in Remark \ref{rk:computer-verification}.

\input{latex-input/table-1-4}
\end{proof}

\subsection{Special Gadgets}

The following proposition is well-known (see \cite{zhang} and \cite{zhang2013-expansion}).
\begin{prop} \label{ref:plus-criterion-clique}
    Let $d \geq 3$, and $H=K_{d}$, and $\delta > 0$ arbitrary. Then, $\sigma(A_{\Ga}) \cap [-d,-2-\delta] =\emptyset$ and $\sigma(A_{\Ga}) \cap [\delta,d-2-\delta] =\emptyset$ for any $\Ga=\Ga_{G,H,\phi}.$
\end{prop}

\begin{defn}
    Let $X, Y$ be any two graphs. The Cartesian product of $X$ and $Y$, denoted $X \square Y,$ is the graph on the vertex set $V(X) \times V(Y),$ and satisfies: $(x,y) \sim (x',y')$ if and only if: $x=x'$ and $y \sim_Y y',$ or, $y=y'$ and $x \sim_X x'.$
\end{defn}

We will also need the following lemma.

\begin{lemma} \label{lemma:bottom-two-interlacing}
    Let $G$ be any graph with at least one edge and $H$ is a graph obtained by deleting one vertex from $G$. Let the eigenvalues of $G$ and $H$ be:
    \begin{gather*}
        \theta_1 \leq \theta_2 \leq \cdots \leq \theta_n, \quad \mu_1 \leq \mu_2 \leq \cdots \leq \mu_{n-1},
    \end{gather*}
    respectively. Let $k$ be the smallest positive integer such that $\theta_{k} < \theta_{k+1}.$ Then, $\mu_k \geq \theta_1 + \theta_{k+1}$ In particular, $\sigma(H) \subset \{\theta_1\} \cup [\theta_k + \theta_{k+1}, \infty)$.
\end{lemma}

\begin{proof}
    It follows by Cauchy's interlacing theorem that $\mu_i=\theta_1$, $i=1,\cdots,k-1$, and $\mu_i \leq \theta_{i+1}$, $i=k+1, \cdots,n-1$. Thus,
    \begin{gather*}
        \sum_{i=1}^{k-1} \mu_i + \sum_{i=k+1}^{n-1} \mu_i \leq \sum_{i=1}^{k-1}\theta_i + \sum_{i=k+2}^{n}\theta_{i}.
    \end{gather*}
    Since $\sum_{i=1}^{n}\theta_i=\sum_{i=1}^{n-1}\mu_i=0,$ the last inequality is equivalent to $\mu_k \geq \theta_k+\theta_{k+1}$.
\end{proof}

Cartesian products are commutative and associative (up to graph isomorphism). Furthermore, if $X$ has eigenvalues $\la_1 \geq \cdots \geq \la_n$ and $Y$ has eigenvalues $\mu_1 \geq \cdots \geq \mu_m,$ then $X \square Y$ has eigenvalues $\la_i + \mu_j, i=1,\cdots,n, j=1,\cdots,m.$ From here, we obtain:

\begin{prop}
    If $p,q,r,s \geq 3$ and $K=K_p \square K_q \square K_r \square K_s$, then the smallest eigenvalue of $K$ is $-4$ with multiplicity $(a-1)(b-1)(c-1)(d-1) \geq 2$ and the second smallest eigenvalue (not counting multiplicities) of $K$ is $\min\{p,q,r,s\}-4$.
\end{prop}

\subsection{The $d\in \{4,5,6,7\}$ Cases} \label{subsection:d-4-7=cases}

\begin{theorem} \label{thm:expander-families-gap-whole-interval-d-4-7}
    For $4 \leq d \leq 7,$ there exist $d$-gadgets $H_{d,i},i=1,\cdots,t_d$, $t_d \leq 6$, such that if $(G_n)_{n \in \N}$ is any $d$-regular expander family and $\mathcal{G}$ is any $d$-regular Ramanujan family, and
    \begin{gather*}
        \mathcal{G}_{d,i}=(\Ga_{G_n, H_{d,i},\phi_{n,d,i}})_{n \in \N}, \quad i=1,\cdots,t_d
    \end{gather*}
    for some choices of the bijections $\{\phi_{n,d,i}\}$, then $\mathcal{G}_{d,i},i=1,2,3,4,$ and $\mathcal{G}$ are four $d$-regular expander families such that:
    \begin{gather*}
        \Gap(\mathcal{G}) \cup \bigcup_{i=1}^{t_d}\Gap(\mathcal{G}_{d,i}) = [-d,d).
    \end{gather*}
\end{theorem}

\begin{proof}
    For $d \in \{4,5,6,7\}$, we provide an explicit list of gadgets, test points, and certified gap intervals satisfying the hypotheses of Corollary \ref{cor:main-applied-corollary} in Figure \ref{fig:covers-d-4-7}, which we verified using exact rational arithmetic. The theorem follows by applying Corollary \ref{cor:main-applied-corollary}.
    
    \input{latex-input/table-1-5}
\end{proof}

\subsection{The $8 \leq d \leq 35$ Cases} \label{subsection:d-8-35=cases}

\begin{theorem} \label{thm:expander-families-gap-whole-interval-d-8-35}
    Let $8 \leq d \leq 35,$ and let $H_1=K_d, H_2=K_{d,d}-v, H_3=K_5 \square K_{d-3}-v.$ If $(G_n)_{n \in \N}$ is any $d$-regular expander family and $\mathcal{G}$ is any $d$-regular Ramanujan family, and 
    \begin{gather*}
        \mathcal{G}_i=(\Gamma_{G_n,H_i, \phi_{n,d,i}})_{n \in \N}, \quad i=1,2,3,
    \end{gather*}
    for some choices of $\{\phi_{n,d,i}\}$, then the four $d$-regular expander families $\mathcal{G}, \mathcal{G}_i,i=1,2,3$ satisfy:
    \begin{gather*}
        \Gap(\mathcal{G}) \cup \bigcup_{i=1}^3 \Gap(\mathcal{G}_i) = [-d,d).
    \end{gather*}
\end{theorem}

\begin{proof}
    For $d=8, \cdots, 35,$ we computationally verify that the gadgets $H$, test points $q$, and closed intervals $[a,b]$ shown in Table \ref{tab:gap-families-d-9-35}, the pair $(H,q)$ certify $[a,b]$, and the collection satisfy the hypotheses in Corollary \ref{cor:main-applied-corollary}. The proof of the theorem follows by applying Corollary \ref{cor:main-applied-corollary}.
    
    \begin{table}[H]
    \centering \renewcommand{\arraystretch}{1.5}
    \begin{tabular}{|c|c|c|c|c|}
    \hline
    gadget $H$ & $H_1=K_d$ & $H_2=K_{d,d}-v$ & $H_3=K_5 \square K_{d-3}-v$ & $H_1=K_d$\\
    \hline
    $[a,b]$ & $\left[-d, -\frac{5}{2}\right]$ & $\left[-3, -\frac{51}{50}\right]$ & $\left[-\frac{41}{40}, \frac{1}{2}\right]$ & $\left[\frac{1}{4}, \frac{2d-5}{2}\right]$\\
    \hline
    $q$ & $-\frac{2d+7}{4}$ & $-\frac{201}{100}$ & $-\frac{21}{80}$ & $\frac{4d-9}{8}$\\
    \hline
    \end{tabular}
    \caption{Gap intervals and gadget graphs for $8 \leq d \leq 35.$}
    \label{tab:gap-families-d-9-35}
    \end{table}
\end{proof}

\subsection{The $d \geq 36$ Cases} \label{subsection:d-36-infinity-cases}


\begin{theorem} \label{thm:expander-families-gap-whole-interval-d-36-infinity}
    For $d \geq 36,$ denote $H_1=(K_{10} \square K_{10} \square K_{10} \square K_{d-26})-v$ and $H_2=K_d$. Then $H_1,H_2$ are $d$-gadgets such that if $\mathcal{G}=(G_n)_{n \in \N}$ is any $d$-regular, non-bipartite Ramanujan family, and if
    \begin{gather*}
        \mathcal{G}_i=(\Gamma_{G_n,H_{i}, \phi_{n,i}})_{n \in \N}, \quad i=1,2,
    \end{gather*}
    for some choices of the bijections $\phi_{n, i},$ then
    \begin{gather*}
        \Gap(\mathcal{G}_1) \cup \Gap(\mathcal{G}_2) = [-d,d).
    \end{gather*}
\end{theorem}

We note that non-bipartite Ramanujan families of each degree $d \geq 3$ are known to exist (see \cite{huang-mckenzie-yau}).

\begin{proof}
    Fix $d \geq 36$ and denote $H=H_1$. Then $H, H_2$ are $d$-gadgets. If $G'$ is any $d$-regular graph, then by Theorem 2.1 in \cite{zhang}, $\sigma(\Gamma_{G',H_2})$ consists of $0,-2,$ and the solutions of the quadratic equation $x^2-(d-2)x-d=\la,$ where $\la \in \sigma(G').$ The quadratic function $f(x)=x^2-(d-2)x-d$ is strictly decreasing on $\left( -\infty, \frac{d-2}{2}\right)$ and strictly increasing on $\left( \frac{d-2}{2}, \infty\right),$ and $f^{-1}(d)=\{-2,d\}, f^{-1}(-d)=\{0, d-2\}.$ Furthermore, if $G'$ is a $d$-regular Ramanujan graph, then $\sigma(G') \cap (2\sqrt{d-1},d) = \emptyset,$ hence
    \begin{gather*}
        \sigma(\Ga_{G', H_2}) \subset [-2,0] \cup \left[d-2,r\right] \cup \{d\}=[-2,0] \cup \left[d-2,\,r\right] \cup \{d\}, 
    \end{gather*}
    where
    \begin{gather*}
        r=\frac{d-2+\sqrt{(d-2)^2+4(d+2\sqrt{d-1})}}{2}=\frac{d-2+\sqrt{(d^2+4+8\sqrt{d-1}}}{2}.
    \end{gather*}
    We will now show that $G$ is any $d$-regular graph, then,
    \begin{gather*}
        \sigma(\Ga_{G,H_1}) \cap \left((-3,1) \cup \left[ d-3,\,d-1+\frac{5}{\sqrt{d}}\right]\right) = \emptyset.
    \end{gather*}

    The theorem will then follow since $d-1+\frac{5}{\sqrt{d}} > \frac{d-2+\sqrt{(d^2+4+8\sqrt{d-1}}}{2}$ for all $d.$ For any graph/symmetric matrix of order $m$, we will denote by $\lambda_1(\cdot) \geq \cdots \geq \lambda_m(\cdot)$ the (real) eigenvalues of the graph or the matrix. Fix $m=|V(H_1)|=1000(d-26)-1.$ Denote $H'=K_{10}\square  K_{10}\square K_{10}\square K_{d-26}.$ We have:
    \begin{gather*}
        \lambda_1(H')=d, \quad \lambda_2(H')=d-10, \quad \text{and so, } \lambda_2(H) \leq d-10,
    \end{gather*}
    where the last inequality follows by Cauchy's interlacing theorem. Furthermore,
    \begin{gather*}
        \lambda_1(H) \geq d_{\text{ave}}(H) = \frac{1^TA_H1}{1^T1}= \frac{d(d-1)+(m-d)d}{m}=d \left(1- \frac{1}{m}\right).
    \end{gather*}
    We will now show that if $\la \in I=\left[ d-3,d-1+\frac{5}{\sqrt{d}}\right]$ and $|a| \geq 1,$ then, $a \not \in \sigma(M(\la)),$ which shows that $U_H \cap I = \emptyset,$ and $\|M(\la)\| < 1,$ which then shows that $\sigma(\Ga_{G,H}) \cap I = \emptyset.$ Now, fix $\la \in I$ and $|a|\geq 1.$ By Lemma \ref{lemma:m-to-a-eigenvalue}, it suffices to show that $0 \not \in \sigma\left(A-\la I+ \frac{1}{a}I_P \right)$. By Weyl's inequality,
    \begin{gather*}
        \lambda_2\left(A-\la I+ \frac{1}{a}I_P \right) \leq \lambda_2(A-\la I) + \|I_P\| \leq d-10-(d-3) + 1=-6. 
    \end{gather*}
    On the other hand,
    \begin{gather*}
        \lambda_1\left(A-\la I+ \frac{1}{a}I_P \right) \geq \frac{1^T \left(A-\la I+ \frac{1}{a}I_P \right) 1}{1^T1} = d_{\text{ave}}(H)-\lambda + \frac{d}{am} \geq  d\left(1-\frac{1}{m}\right)-\left(d-1+\frac{5}{\sqrt{d}}\right)-\frac{d}{m}\\
        \geq 1-2\frac{d}{m}-\frac{5}{\sqrt{d}}=1-2\frac{d}{1000(d-26)-1}-\frac{5}{\sqrt{d}}>0.
    \end{gather*}
    This proves that $\sigma(\Ga_{G,H}) \cap I=\emptyset$. Finally, note that the two smallest two distinct eigenvalues of $H'$ are $-4$ and $6$ hence by Lemma \ref{lemma:bottom-two-interlacing}, we conclude that
    \begin{gather*}
        \sigma(A) \subset \{-4\} \cup [2, \infty).
    \end{gather*}
    By Proposition \ref{prop:criterion-plus}, we conclude that $\sigma(\Ga_{G,H}) \cap (-3,1) = \emptyset.$ This completes the proof of the theorem.
\end{proof}

\section*{Acknowledgment}
I am grateful to my adviser, Alexander Gamburd, for posing the question of whether cubic expanders can have a gap around $0$ and for suggesting that the triangle insertion method of Koll\'ar and Sarnak might be generalized. The present work grew out of this question and this suggestion. I have benefited greatly from our many discussions throughout the development of this project, and I especially appreciate his continued encouragement, enthusiasm, and confidence in my work.
\printbibliography
\end{document}

%% file: latex-input/table-1-4.tex
\begin{figure}[H]
\centering
\begin{minipage}[c]{0.655\textwidth}\centering
\begin{tikzpicture}[
  x=1.36cm, y=0.95cm,
  bar/.style={line width=4pt,line cap=butt},
  barA/.style={bar,black}, barB/.style={bar,black!55}, barC/.style={bar,black!25},
  tp/.style={circle,fill=white,draw=black,inner sep=0pt,minimum size=3.4pt,line width=0.5pt},
  lab/.style={font=\scriptsize}]
\draw[line width=0.6pt] (-3,0) -- (3,0);
\foreach \x/\t in {-3/{-3},-2/{-2},-1/{-1},0/{0},1/{1},2/{2},3/{3}}
  {\draw (\x,-0.07) -- (\x,0.07); \node[lab,below=1pt] at (\x,-0.07) {$\t$};}
\draw[dashed,gray] (2.8284,-0.45) node[lab,below,black] {$2\sqrt2$} -- (2.8284,1.6);
\draw[dashed,gray] (-2.8284,-0.45) node[lab,below,black] {$-2\sqrt2$} -- (-2.8284,1.6);
\draw[barA] (-3,1.05) -- (-2.5,1.05);        \node[tp] at (-2.75,1.05) {};
\draw[barA] (-1.41,1.05) -- (-0.2,1.05);     \node[tp] at (-1,1.05) {};
\draw[barA] (1.4286,1.05) -- (2.4,1.05);     \node[tp] at (2,1.05) {};
\draw[barB] (-2.54,0.75) -- (-2.05,0.75);    \node[tp] at (-2.5,0.75) {};
\draw[barB] (0.88,0.75) -- (1.45,0.75);      \node[tp] at (1,0.75) {};
\draw[barB] (2.72,0.75) -- (2.8333,0.75);    \node[tp] at (2.75,0.75) {};
\draw[barC] (-2.1,0.45) -- (-1.4,0.45);      \node[tp] at (-2,0.45) {};
\draw[barC] (-0.25,0.45) -- (0.9,0.45);      \node[tp] at (0,0.45) {};
\draw[barC] (2.25,0.45) -- (2.74,0.45);      \node[tp] at (2.5,0.45) {};
\node[lab,anchor=east] at (-3.1,1.05) {$H_A$};
\node[lab,anchor=east] at (-3.1,0.75) {$H_B$};
\node[lab,anchor=east] at (-3.1,0.45) {$H_C$};
\draw[line width=5pt,black!12] (-3,1.4) -- (2.8333,1.4); \draw[line width=0.4pt] (-3,1.2) -- (-3,1.6) (2.8333,1.2) -- (2.8333,1.6);
\node[lab,anchor=east] at (-3.1,1.4) {union};
\draw[line width=5pt,pattern=north east lines,pattern color=black!50] (2.8284,1.4) -- (3,1.4);
\node[lab,anchor=west] at (3.05,1.4) {$(2\sqrt2,3)$};
\end{tikzpicture}

\vspace{3pt}
\begin{tikzpicture}[x=1cm,y=1cm,
  port/.style={circle,draw,fill=white,inner sep=0pt,minimum size=4.6pt,line width=0.7pt},
  inner/.style={circle,draw,fill=black,inner sep=0pt,minimum size=3.2pt,line width=0.4pt},
  gedge/.style={line width=0.5pt,black}, lab/.style={font=\scriptsize}]
\begin{scope}[shift={(-3.5,-0.25)},scale=0.86]
\node[port] (nA0) at (0.000,0.575) {};
\node[port] (nA1) at (-0.498,-0.288) {};
\node[port] (nA2) at (0.498,-0.288) {};
\node[inner] (nA3) at (0.000,1.150) {};
\node[inner] (nA4) at (-0.996,-0.575) {};
\node[inner] (nA5) at (0.996,-0.575) {};
\node[inner] (nA6) at (0.000,0.000) {};
\draw[gedge] (nA0) -- (nA3);
\draw[gedge] (nA0) -- (nA6);
\draw[gedge] (nA1) -- (nA4);
\draw[gedge] (nA1) -- (nA6);
\draw[gedge] (nA2) -- (nA5);
\draw[gedge] (nA2) -- (nA6);
\draw[gedge] (nA3) -- (nA4);
\draw[gedge] (nA3) -- (nA5);
\draw[gedge] (nA4) -- (nA5);
\end{scope}
\begin{scope}[shift={(0,0)},scale=0.72]
\node[port] (nB0) at (-1.300,-1.150) {};
\node[port] (nB1) at (1.300,-1.150) {};
\node[port] (nB2) at (1.300,0.500) {};
\node[inner] (nB3) at (-1.300,0.950) {};
\node[inner] (nB4) at (-1.300,0.050) {};
\node[inner] (nB5) at (-0.700,0.500) {};
\node[inner] (nB6) at (-1.900,0.500) {};
\node[inner] (nB7) at (0.700,0.500) {};
\node[inner] (nB8) at (1.900,0.500) {};
\node[inner] (nB9) at (1.300,0.950) {};
\node[inner] (nB10) at (1.300,0.050) {};
\node[inner] (nB11) at (1.900,-0.600) {};
\node[inner] (nB12) at (-1.900,-0.600) {};
\node[inner] (nB13) at (-0.700,-0.600) {};
\node[inner] (nB14) at (0.700,-0.600) {};
\draw[gedge] (nB0) -- (nB12);
\draw[gedge] (nB0) -- (nB13);
\draw[gedge] (nB1) -- (nB11);
\draw[gedge] (nB1) -- (nB14);
\draw[gedge] (nB2) -- (nB9);
\draw[gedge] (nB2) -- (nB10);
\draw[gedge] (nB3) -- (nB4);
\draw[gedge] (nB3) -- (nB5);
\draw[gedge] (nB3) -- (nB6);
\draw[gedge] (nB4) -- (nB5);
\draw[gedge] (nB4) -- (nB6);
\draw[gedge] (nB5) -- (nB7);
\draw[gedge] (nB6) -- (nB12);
\draw[gedge] (nB7) -- (nB9);
\draw[gedge] (nB7) -- (nB10);
\draw[gedge] (nB8) -- (nB9);
\draw[gedge] (nB8) -- (nB10);
\draw[gedge] (nB8) -- (nB11);
\draw[gedge] (nB11) -- (nB14);
\draw[gedge] (nB12) -- (nB13);
\draw[gedge] (nB13) -- (nB14);
\end{scope}
\begin{scope}[shift={(3.5,-0.03)},scale=0.86]
\node[port] (nC0) at (-0.866,-0.500) {};
\node[port] (nC1) at (0.000,1.000) {};
\node[port] (nC2) at (0.866,-0.500) {};
\node[inner] (nC3) at (0.000,0.450) {};
\node[inner] (nC4) at (-0.390,-0.225) {};
\node[inner] (nC5) at (0.390,-0.225) {};
\node[inner] (nC6) at (0.000,0.000) {};
\node[inner] (nC7) at (-0.985,0.174) {};
\node[inner] (nC8) at (-0.643,0.766) {};
\node[inner] (nC9) at (-0.342,-0.940) {};
\node[inner] (nC10) at (0.643,0.766) {};
\node[inner] (nC11) at (0.985,0.174) {};
\node[inner] (nC12) at (0.342,-0.940) {};
\draw[gedge] (nC0) -- (nC7);
\draw[gedge] (nC0) -- (nC9);
\draw[gedge] (nC1) -- (nC8);
\draw[gedge] (nC1) -- (nC10);
\draw[gedge] (nC2) -- (nC11);
\draw[gedge] (nC2) -- (nC12);
\draw[gedge] (nC3) -- (nC6);
\draw[gedge] (nC3) -- (nC7);
\draw[gedge] (nC3) -- (nC11);
\draw[gedge] (nC4) -- (nC6);
\draw[gedge] (nC4) -- (nC8);
\draw[gedge] (nC4) -- (nC12);
\draw[gedge] (nC5) -- (nC6);
\draw[gedge] (nC5) -- (nC9);
\draw[gedge] (nC5) -- (nC10);
\draw[gedge] (nC7) -- (nC8);
\draw[gedge] (nC9) -- (nC12);
\draw[gedge] (nC10) -- (nC11);
\end{scope}
\node[lab] at (-3.5,-1.18) {$H_A$:\ \texttt{FCS\char`\~?}};
\node[lab] at (0,-1.18) {$H_B$:\ \texttt{N?CWoG?GXBGC\_\_\_?g?g}};
\node[lab] at (3.5,-1.18) {$H_C$:\ \texttt{L???\{`H`AGE@IC}};
\end{tikzpicture}
\end{minipage}\hfill
\begin{minipage}[c]{0.315\textwidth}\centering
\footnotesize\renewcommand{\arraystretch}{1.12}
\begin{tabular}{@{}c l c c@{}}
\toprule
$i$ & $[a_i,b_i]$ & $q_i$ & $H_i$\\
\midrule
1 & $[-3,\,-\tfrac52]$                     & $-\tfrac{11}{4}$ & $H_A$\\
2 & $[-\tfrac{127}{50},\,-\tfrac{41}{20}]$ & $-\tfrac52$      & $H_B$\\
3 & $[-\tfrac{21}{10},\,-\tfrac75]$        & $-2$             & $H_C$\\
4 & $[-\tfrac{141}{100},\,-\tfrac15]$      & $-1$             & $H_A$\\
5 & $[-\tfrac14,\,\tfrac{9}{10}]$          & $0$              & $H_C$\\
6 & $[\tfrac{22}{25},\,\tfrac{29}{20}]$    & $1$              & $H_B$\\
7 & $[\tfrac{10}{7},\,\tfrac{12}{5}]$      & $2$              & $H_A$\\
8 & $[\tfrac94,\,\tfrac{137}{50}]$         & $\tfrac52$       & $H_C$\\
9 & $[\tfrac{68}{25},\,\tfrac{17}{6}]$     & $\tfrac{11}{4}$  & $H_B$\\
\bottomrule
\end{tabular}
\end{minipage}
\captionsetup{font=small}
\caption{Top left: the certified intervals $[a_i,b_i]$ for each gadget, with test points $q_i$ (white dots) at which $I\pm M_{H_i}(q_i)$ are verified to be positive definite in exact arithmetic; with the Ramanujan interval $(2\sqrt2,3)$ (hatched) they cover $[-3,3)$. Bottom left: the gadgets and their graph6 strings; open circles are ports.}
\label{fig:d3-2}
\end{figure}

%% file: latex-input/table-1-5.tex
\begin{figure}[htpb]
\centering
\begin{tikzpicture}[x=1cm,y=1cm,
  used/.style={line width=3.6pt,line cap=butt,black},
  tp/.style={circle,fill=white,draw=black,inner sep=0pt,minimum size=3pt,line width=0.45pt},
  lab/.style={font=\scriptsize,inner sep=0pt}, tick/.style={font=\tiny,inner sep=1pt}, hd/.style={font=\scriptsize\itshape,inner sep=0pt}]
\node[hd,anchor=west] at (4.300,0.420) {graph6};
\node[hd,anchor=west] at (5.750,0.420) {certified interval $[a,b]$};
\node[hd,anchor=east] at (10.050,0.420) {test point $q$};
\draw[line width=0.4pt] (4.300,0.240) -- (10.050,0.240);
\node[font=\small,anchor=east,inner sep=0pt] at (-4.150,0.120) {$d=4$};
\draw[densely dashed,black!45,line width=0.3pt] (-3.4641,-2.620) -- (-3.4641,-0.080);
\node[tick,above] at (-3.4641,-0.100) {$-2\sqrt3$};
\draw[densely dashed,black!45,line width=0.3pt] (3.4641,-2.620) -- (3.4641,-0.080);
\node[tick,above] at (3.4641,-0.100) {$2\sqrt3$};
\node[lab,anchor=east] at (-4.150,-0.410) {Ramanujan};
\draw[black!12,line width=0.25pt] (-4.000,-0.410) -- (4.000,-0.410);
\fill[pattern=north east lines,pattern color=black] (3.4641,-0.473) rectangle (4.000,-0.347);
\node[lab,anchor=west] at (5.750,-0.410) {$(2\sqrt3,\,4)$};
\node[lab,anchor=east] at (-4.150,-0.820) {$K_4$};
\draw[black!12,line width=0.25pt] (-4.000,-0.820) -- (4.000,-0.820);
\draw[used] (-4.0000,-0.820) -- (-2.2500,-0.820);
\draw[used] (0.1000,-0.820) -- (1.7500,-0.820);
\node[tp] at (-3.0000,-0.820) {};
\node[tp] at (1.0000,-0.820) {};
\node[lab,anchor=west] at (5.750,-0.820) {$[-4,\,-\tfrac{9}{4}],\ \ [\tfrac{1}{10},\,\tfrac{7}{4}]$};
\node[lab,anchor=east] at (10.050,-0.820) {$-3,\ \ 1$};
\node[lab,anchor=east] at (-4.150,-1.230) {$K_{4,4}-v$};
\draw[black!12,line width=0.25pt] (-4.000,-1.230) -- (4.000,-1.230);
\draw[used] (-2.5000,-1.230) -- (-1.2500,-1.230);
\draw[used] (1.5000,-1.230) -- (2.7500,-1.230);
\node[tp] at (-2.0000,-1.230) {};
\node[tp] at (2.0000,-1.230) {};
\node[lab,anchor=west] at (5.750,-1.230) {$[-\tfrac{5}{2},\,-\tfrac{5}{4}],\ \ [\tfrac{3}{2},\,\tfrac{11}{4}]$};
\node[lab,anchor=east] at (10.050,-1.230) {$-2,\ \ 2$};
\node[lab,anchor=east] at (-4.150,-1.640) {$H_{4,1}$};
\draw[black!12,line width=0.25pt] (-4.000,-1.640) -- (4.000,-1.640);
\draw[used] (-1.4000,-1.640) -- (-0.1000,-1.640);
\node[tp] at (-1.0000,-1.640) {};
\node[lab,anchor=west] at (4.300,-1.640) {\texttt{FsLZW}};
\node[lab,anchor=west] at (5.750,-1.640) {$[-\tfrac{7}{5},\,-\tfrac{1}{10}]$};
\node[lab,anchor=east] at (10.050,-1.640) {$-1$};
\node[lab,anchor=east] at (-4.150,-2.050) {$H_{4,2}$};
\draw[black!12,line width=0.25pt] (-4.000,-2.050) -- (4.000,-2.050);
\draw[used] (-0.1250,-2.050) -- (0.1250,-2.050);
\node[tp] at (0.0000,-2.050) {};
\node[lab,anchor=west] at (4.300,-2.050) {\texttt{H@eirJB}};
\node[lab,anchor=west] at (5.750,-2.050) {$[-\tfrac{1}{8},\,\tfrac{1}{8}]$};
\node[lab,anchor=east] at (10.050,-2.050) {$0$};
\node[lab,anchor=east] at (-4.150,-2.460) {$H_{4,3}$};
\draw[black!12,line width=0.25pt] (-4.000,-2.460) -- (4.000,-2.460);
\draw[used] (2.5000,-2.460) -- (3.4800,-2.460);
\node[tp] at (3.0000,-2.460) {};
\node[lab,anchor=west] at (4.300,-2.460) {\texttt{HF?i[\textasciicircum{}g}};
\node[lab,anchor=west] at (5.750,-2.460) {$[\tfrac{5}{2},\,\tfrac{87}{25}]$};
\node[lab,anchor=east] at (10.050,-2.460) {$3$};
\draw[line width=0.5pt] (-4.000,-2.620) -- (4.000,-2.620);
\draw[line width=0.4pt] (-4.0000,-2.670) -- (-4.0000,-2.570); \node[tick,below] at (-4.0000,-2.650) {$-4$};
\draw[line width=0.4pt] (-3.0000,-2.670) -- (-3.0000,-2.570); \node[tick,below] at (-3.0000,-2.650) {$-3$};
\draw[line width=0.4pt] (-2.0000,-2.670) -- (-2.0000,-2.570); \node[tick,below] at (-2.0000,-2.650) {$-2$};
\draw[line width=0.4pt] (-1.0000,-2.670) -- (-1.0000,-2.570); \node[tick,below] at (-1.0000,-2.650) {$-1$};
\draw[line width=0.4pt] (0.0000,-2.670) -- (0.0000,-2.570); \node[tick,below] at (0.0000,-2.650) {$0$};
\draw[line width=0.4pt] (1.0000,-2.670) -- (1.0000,-2.570); \node[tick,below] at (1.0000,-2.650) {$1$};
\draw[line width=0.4pt] (2.0000,-2.670) -- (2.0000,-2.570); \node[tick,below] at (2.0000,-2.650) {$2$};
\draw[line width=0.4pt] (3.0000,-2.670) -- (3.0000,-2.570); \node[tick,below] at (3.0000,-2.650) {$3$};
\draw[line width=0.4pt] (4.0000,-2.670) -- (4.0000,-2.570); \node[tick,below] at (4.0000,-2.650) {$4$};
\node[font=\small,anchor=east,inner sep=0pt] at (-4.150,-3.500) {$d=5$};
\draw[densely dashed,black!45,line width=0.3pt] (-3.2000,-6.650) -- (-3.2000,-3.700);
\node[tick,above] at (-3.2000,-3.720) {$-4$};
\draw[densely dashed,black!45,line width=0.3pt] (3.2000,-6.650) -- (3.2000,-3.700);
\node[tick,above] at (3.2000,-3.720) {$4$};
\node[lab,anchor=east] at (-4.150,-4.030) {Ramanujan};
\draw[black!12,line width=0.25pt] (-4.000,-4.030) -- (4.000,-4.030);
\fill[pattern=north east lines,pattern color=black] (3.2000,-4.093) rectangle (4.000,-3.967);
\node[lab,anchor=west] at (5.750,-4.030) {$(4,\,5)$};
\node[lab,anchor=east] at (-4.150,-4.440) {$K_5$};
\draw[black!12,line width=0.25pt] (-4.000,-4.440) -- (4.000,-4.440);
\draw[used] (-4.0000,-4.440) -- (-1.6400,-4.440);
\draw[used] (0.0200,-4.440) -- (2.0000,-4.440);
\node[tp] at (-2.4000,-4.440) {};
\node[tp] at (0.8000,-4.440) {};
\node[lab,anchor=west] at (5.750,-4.440) {$[-5,\,-\tfrac{41}{20}],\ \ [\tfrac{1}{40},\,\tfrac{5}{2}]$};
\node[lab,anchor=east] at (10.050,-4.440) {$-3,\ \ 1$};
\node[lab,anchor=east] at (-4.150,-4.850) {$H_{5,1}$};
\draw[black!12,line width=0.25pt] (-4.000,-4.850) -- (4.000,-4.850);
\draw[used] (-1.6640,-4.850) -- (-1.5200,-4.850);
\node[tp] at (-1.6000,-4.850) {};
\node[lab,anchor=west] at (4.300,-4.850) {\texttt{HqIzctN}};
\node[lab,anchor=west] at (5.750,-4.850) {$[-\tfrac{52}{25},\,-\tfrac{19}{10}]$};
\node[lab,anchor=east] at (10.050,-4.850) {$-2$};
\node[lab,anchor=east] at (-4.150,-5.260) {$H_{5,2}$};
\draw[black!12,line width=0.25pt] (-4.000,-5.260) -- (4.000,-5.260);
\draw[used] (-1.5360,-5.260) -- (-0.8800,-5.260);
\draw[used] (1.6000,-5.260) -- (3.2800,-5.260);
\node[tp] at (-1.2000,-5.260) {};
\node[tp] at (2.4000,-5.260) {};
\node[lab,anchor=west] at (4.300,-5.260) {\texttt{HLre\textasciigrave{}[\textasciicircum{}}};
\node[lab,anchor=west] at (5.750,-5.260) {$[-\tfrac{48}{25},\,-\tfrac{11}{10}],\ \ [2,\,\tfrac{41}{10}]$};
\node[lab,anchor=east] at (10.050,-5.260) {$-\tfrac{3}{2},\ \ 3$};
\node[lab,anchor=east] at (-4.150,-5.670) {$H_{5,3}$};
\draw[black!12,line width=0.25pt] (-4.000,-5.670) -- (4.000,-5.670);
\draw[used] (-1.1200,-5.670) -- (-0.6400,-5.670);
\node[tp] at (-0.8000,-5.670) {};
\node[lab,anchor=west] at (4.300,-5.670) {\texttt{Hz\char`\_i[k\textasciicircum{}}};
\node[lab,anchor=west] at (5.750,-5.670) {$[-\tfrac{7}{5},\,-\tfrac{4}{5}]$};
\node[lab,anchor=east] at (10.050,-5.670) {$-1$};
\node[lab,anchor=east] at (-4.150,-6.080) {$H_{5,4}$};
\draw[black!12,line width=0.25pt] (-4.000,-6.080) -- (4.000,-6.080);
\draw[used] (-0.7200,-6.080) -- (-0.0800,-6.080);
\node[tp] at (-0.4000,-6.080) {};
\node[lab,anchor=west] at (4.300,-6.080) {\texttt{HpP\char`\|Uc\textasciicircum{}}};
\node[lab,anchor=west] at (5.750,-6.080) {$[-\tfrac{9}{10},\,-\tfrac{1}{10}]$};
\node[lab,anchor=east] at (10.050,-6.080) {$-\tfrac{1}{2}$};
\node[lab,anchor=east] at (-4.150,-6.490) {$H_{5,5}$};
\draw[black!12,line width=0.25pt] (-4.000,-6.490) -- (4.000,-6.490);
\draw[used] (-0.1200,-6.490) -- (0.0400,-6.490);
\node[tp] at (0.0000,-6.490) {};
\node[lab,anchor=west] at (4.300,-6.490) {\texttt{HpQm\textasciigrave{}\char`\|]}};
\node[lab,anchor=west] at (5.750,-6.490) {$[-\tfrac{3}{20},\,\tfrac{1}{20}]$};
\node[lab,anchor=east] at (10.050,-6.490) {$0$};
\draw[line width=0.5pt] (-4.000,-6.650) -- (4.000,-6.650);
\draw[line width=0.4pt] (-4.0000,-6.700) -- (-4.0000,-6.600); \node[tick,below] at (-4.0000,-6.680) {$-5$};
\draw[line width=0.4pt] (-3.2000,-6.700) -- (-3.2000,-6.600); \node[tick,below] at (-3.2000,-6.680) {$-4$};
\draw[line width=0.4pt] (-2.4000,-6.700) -- (-2.4000,-6.600); \node[tick,below] at (-2.4000,-6.680) {$-3$};
\draw[line width=0.4pt] (-1.6000,-6.700) -- (-1.6000,-6.600); \node[tick,below] at (-1.6000,-6.680) {$-2$};
\draw[line width=0.4pt] (-0.8000,-6.700) -- (-0.8000,-6.600); \node[tick,below] at (-0.8000,-6.680) {$-1$};
\draw[line width=0.4pt] (0.0000,-6.700) -- (0.0000,-6.600); \node[tick,below] at (0.0000,-6.680) {$0$};
\draw[line width=0.4pt] (0.8000,-6.700) -- (0.8000,-6.600); \node[tick,below] at (0.8000,-6.680) {$1$};
\draw[line width=0.4pt] (1.6000,-6.700) -- (1.6000,-6.600); \node[tick,below] at (1.6000,-6.680) {$2$};
\draw[line width=0.4pt] (2.4000,-6.700) -- (2.4000,-6.600); \node[tick,below] at (2.4000,-6.680) {$3$};
\draw[line width=0.4pt] (3.2000,-6.700) -- (3.2000,-6.600); \node[tick,below] at (3.2000,-6.680) {$4$};
\draw[line width=0.4pt] (4.0000,-6.700) -- (4.0000,-6.600); \node[tick,below] at (4.0000,-6.680) {$5$};
\node[font=\small,anchor=east,inner sep=0pt] at (-4.150,-7.530) {$d=6$};
\draw[densely dashed,black!45,line width=0.3pt] (-2.9814,-9.450) -- (-2.9814,-7.730);
\node[tick,above] at (-2.9814,-7.750) {$-2\sqrt5$};
\draw[densely dashed,black!45,line width=0.3pt] (2.9814,-9.450) -- (2.9814,-7.730);
\node[tick,above] at (2.9814,-7.750) {$2\sqrt5$};
\node[lab,anchor=east] at (-4.150,-8.060) {Ramanujan};
\draw[black!12,line width=0.25pt] (-4.000,-8.060) -- (4.000,-8.060);
\fill[pattern=north east lines,pattern color=black] (2.9814,-8.123) rectangle (4.000,-7.997);
\node[lab,anchor=west] at (5.750,-8.060) {$(2\sqrt5,\,6)$};
\node[lab,anchor=east] at (-4.150,-8.470) {$K_6$};
\draw[black!12,line width=0.25pt] (-4.000,-8.470) -- (4.000,-8.470);
\draw[used] (-4.0000,-8.470) -- (-2.0000,-8.470);
\draw[used] (0.0741,-8.470) -- (2.3333,-8.470);
\node[tp] at (-2.6667,-8.470) {};
\node[tp] at (0.6667,-8.470) {};
\node[lab,anchor=west] at (5.750,-8.470) {$[-6,\,-3],\ \ [\tfrac{1}{9},\,\tfrac{7}{2}]$};
\node[lab,anchor=east] at (10.050,-8.470) {$-4,\ \ 1$};
\node[lab,anchor=east] at (-4.150,-8.880) {$K_{6,6}-v$};
\draw[black!12,line width=0.25pt] (-4.000,-8.880) -- (4.000,-8.880);
\draw[used] (-2.6667,-8.880) -- (-0.7333,-8.880);
\node[tp] at (-1.3333,-8.880) {};
\node[lab,anchor=west] at (5.750,-8.880) {$[-4,\,-\tfrac{11}{10}]$};
\node[lab,anchor=east] at (10.050,-8.880) {$-2$};
\node[lab,anchor=east] at (-4.150,-9.290) {$C_{20}(2,5,6)-v$};
\draw[black!12,line width=0.25pt] (-4.000,-9.290) -- (4.000,-9.290);
\draw[used] (-0.7778,-9.290) -- (0.1333,-9.290);
\draw[used] (2.0000,-9.290) -- (3.3333,-9.290);
\node[tp] at (0.0000,-9.290) {};
\node[tp] at (2.6667,-9.290) {};
\node[lab,anchor=west] at (5.750,-9.290) {$[-\tfrac{7}{6},\,\tfrac{1}{5}],\ \ [3,\,5]$};
\node[lab,anchor=east] at (10.050,-9.290) {$0,\ \ 4$};
\draw[line width=0.5pt] (-4.000,-9.450) -- (4.000,-9.450);
\draw[line width=0.4pt] (-4.0000,-9.500) -- (-4.0000,-9.400); \node[tick,below] at (-4.0000,-9.480) {$-6$};
\draw[line width=0.4pt] (-3.3333,-9.500) -- (-3.3333,-9.400); \node[tick,below] at (-3.3333,-9.480) {$-5$};
\draw[line width=0.4pt] (-2.6667,-9.500) -- (-2.6667,-9.400); \node[tick,below] at (-2.6667,-9.480) {$-4$};
\draw[line width=0.4pt] (-2.0000,-9.500) -- (-2.0000,-9.400); \node[tick,below] at (-2.0000,-9.480) {$-3$};
\draw[line width=0.4pt] (-1.3333,-9.500) -- (-1.3333,-9.400); \node[tick,below] at (-1.3333,-9.480) {$-2$};
\draw[line width=0.4pt] (-0.6667,-9.500) -- (-0.6667,-9.400); \node[tick,below] at (-0.6667,-9.480) {$-1$};
\draw[line width=0.4pt] (0.0000,-9.500) -- (0.0000,-9.400); \node[tick,below] at (0.0000,-9.480) {$0$};
\draw[line width=0.4pt] (0.6667,-9.500) -- (0.6667,-9.400); \node[tick,below] at (0.6667,-9.480) {$1$};
\draw[line width=0.4pt] (1.3333,-9.500) -- (1.3333,-9.400); \node[tick,below] at (1.3333,-9.480) {$2$};
\draw[line width=0.4pt] (2.0000,-9.500) -- (2.0000,-9.400); \node[tick,below] at (2.0000,-9.480) {$3$};
\draw[line width=0.4pt] (2.6667,-9.500) -- (2.6667,-9.400); \node[tick,below] at (2.6667,-9.480) {$4$};
\draw[line width=0.4pt] (3.3333,-9.500) -- (3.3333,-9.400); \node[tick,below] at (3.3333,-9.480) {$5$};
\draw[line width=0.4pt] (4.0000,-9.500) -- (4.0000,-9.400); \node[tick,below] at (4.0000,-9.480) {$6$};
\node[font=\small,anchor=east,inner sep=0pt] at (-4.150,-10.330) {$d=7$};
\draw[densely dashed,black!45,line width=0.3pt] (-2.7994,-12.250) -- (-2.7994,-10.530);
\node[tick,above] at (-2.7994,-10.550) {$-2\sqrt6$};
\draw[densely dashed,black!45,line width=0.3pt] (2.7994,-12.250) -- (2.7994,-10.530);
\node[tick,above] at (2.7994,-10.550) {$2\sqrt6$};
\node[lab,anchor=east] at (-4.150,-10.860) {Ramanujan};
\draw[black!12,line width=0.25pt] (-4.000,-10.860) -- (4.000,-10.860);
\fill[pattern=north east lines,pattern color=black] (2.7994,-10.923) rectangle (4.000,-10.797);
\node[lab,anchor=west] at (5.750,-10.860) {$(2\sqrt6,\,7)$};
\node[lab,anchor=east] at (-4.150,-11.270) {$K_{7,7}-v$};
\draw[black!12,line width=0.25pt] (-4.000,-11.270) -- (4.000,-11.270);
\draw[used] (-3.2381,-11.270) -- (-0.6349,-11.270);
\draw[used] (0.6095,-11.270) -- (3.1429,-11.270);
\node[tp] at (-1.1429,-11.270) {};
\node[tp] at (1.1429,-11.270) {};
\node[lab,anchor=west] at (5.750,-11.270) {$[-\tfrac{17}{3},\,-\tfrac{10}{9}],\ \ [\tfrac{16}{15},\,\tfrac{11}{2}]$};
\node[lab,anchor=east] at (10.050,-11.270) {$-2,\ \ 2$};
\node[lab,anchor=east] at (-4.150,-11.680) {$C_{24}(1,3,7,12)-v$};
\draw[black!12,line width=0.25pt] (-4.000,-11.680) -- (4.000,-11.680);
\draw[used] (-4.0000,-11.680) -- (-3.1429,-11.680);
\draw[used] (-0.6667,-11.680) -- (-0.0952,-11.680);
\node[tp] at (-3.4286,-11.680) {};
\node[tp] at (-0.5714,-11.680) {};
\node[lab,anchor=west] at (5.750,-11.680) {$[-7,\,-\tfrac{11}{2}],\ \ [-\tfrac{7}{6},\,-\tfrac{1}{6}]$};
\node[lab,anchor=east] at (10.050,-11.680) {$-6,\ \ -1$};
\node[lab,anchor=east] at (-4.150,-12.090) {$K_{4,4}\square K_4-v$};
\draw[black!12,line width=0.25pt] (-4.000,-12.090) -- (4.000,-12.090);
\draw[used] (-0.1143,-12.090) -- (0.6349,-12.090);
\node[tp] at (0.0000,-12.090) {};
\node[lab,anchor=west] at (5.750,-12.090) {$[-\tfrac{1}{5},\,\tfrac{10}{9}]$};
\node[lab,anchor=east] at (10.050,-12.090) {$0$};
\draw[line width=0.5pt] (-4.000,-12.250) -- (4.000,-12.250);
\draw[line width=0.4pt] (-4.0000,-12.300) -- (-4.0000,-12.200); \node[tick,below] at (-4.0000,-12.280) {$-7$};
\draw[line width=0.4pt] (-3.4286,-12.300) -- (-3.4286,-12.200); \node[tick,below] at (-3.4286,-12.280) {$-6$};
\draw[line width=0.4pt] (-2.8571,-12.300) -- (-2.8571,-12.200); \node[tick,below] at (-2.8571,-12.280) {$-5$};
\draw[line width=0.4pt] (-2.2857,-12.300) -- (-2.2857,-12.200); \node[tick,below] at (-2.2857,-12.280) {$-4$};
\draw[line width=0.4pt] (-1.7143,-12.300) -- (-1.7143,-12.200); \node[tick,below] at (-1.7143,-12.280) {$-3$};
\draw[line width=0.4pt] (-1.1429,-12.300) -- (-1.1429,-12.200); \node[tick,below] at (-1.1429,-12.280) {$-2$};
\draw[line width=0.4pt] (-0.5714,-12.300) -- (-0.5714,-12.200); \node[tick,below] at (-0.5714,-12.280) {$-1$};
\draw[line width=0.4pt] (0.0000,-12.300) -- (0.0000,-12.200); \node[tick,below] at (0.0000,-12.280) {$0$};
\draw[line width=0.4pt] (0.5714,-12.300) -- (0.5714,-12.200); \node[tick,below] at (0.5714,-12.280) {$1$};
\draw[line width=0.4pt] (1.1429,-12.300) -- (1.1429,-12.200); \node[tick,below] at (1.1429,-12.280) {$2$};
\draw[line width=0.4pt] (1.7143,-12.300) -- (1.7143,-12.200); \node[tick,below] at (1.7143,-12.280) {$3$};
\draw[line width=0.4pt] (2.2857,-12.300) -- (2.2857,-12.200); \node[tick,below] at (2.2857,-12.280) {$4$};
\draw[line width=0.4pt] (2.8571,-12.300) -- (2.8571,-12.200); \node[tick,below] at (2.8571,-12.280) {$5$};
\draw[line width=0.4pt] (3.4286,-12.300) -- (3.4286,-12.200); \node[tick,below] at (3.4286,-12.280) {$6$};
\draw[line width=0.4pt] (4.0000,-12.300) -- (4.0000,-12.200); \node[tick,below] at (4.0000,-12.280) {$7$};
\end{tikzpicture}

\vspace{10pt}
\begin{tikzpicture}[x=1cm,y=1cm,
  port/.style={circle,draw,fill=black,inner sep=0pt,minimum size=4.4pt,line width=0.5pt},
  inner/.style={circle,draw,fill=white,inner sep=0pt,minimum size=3.4pt,line width=0.5pt},
  gedge/.style={line width=0.5pt,black}, lab/.style={font=\scriptsize}]
\begin{scope}[shift={(0,-0.15)},scale=1]
\coordinate (a0) at (0.000,0.000);
\coordinate (a1) at (0.000,0.900);
\coordinate (a2) at (-0.779,-0.450);
\coordinate (a3) at (0.779,-0.450);
\draw[gedge] (a0) -- (a1);
\draw[gedge] (a0) -- (a2);
\draw[gedge] (a0) -- (a3);
\draw[gedge] (a1) -- (a2);
\draw[gedge] (a2) -- (a3);
\draw[gedge] (a1) -- (a3);
\node[port] at (a0) {};
\node[port] at (a1) {};
\node[port] at (a2) {};
\node[port] at (a3) {};
\end{scope}
\begin{scope}[shift={(3.1,0)},scale=1]
\coordinate (b0) at (-0.900,0.600);
\coordinate (b1) at (-0.300,0.600);
\coordinate (b2) at (0.300,0.600);
\coordinate (b3) at (0.900,0.600);
\coordinate (b4) at (-0.600,-0.600);
\coordinate (b5) at (0.000,-0.600);
\coordinate (b6) at (0.600,-0.600);
\draw[gedge] (b0) -- (b4);
\draw[gedge] (b0) -- (b5);
\draw[gedge] (b0) -- (b6);
\draw[gedge] (b1) -- (b4);
\draw[gedge] (b1) -- (b5);
\draw[gedge] (b1) -- (b6);
\draw[gedge] (b2) -- (b4);
\draw[gedge] (b2) -- (b5);
\draw[gedge] (b2) -- (b6);
\draw[gedge] (b3) -- (b4);
\draw[gedge] (b3) -- (b5);
\draw[gedge] (b3) -- (b6);
\node[port] at (b0) {};
\node[port] at (b1) {};
\node[port] at (b2) {};
\node[port] at (b3) {};
\node[inner] at (b4) {};
\node[inner] at (b5) {};
\node[inner] at (b6) {};
\end{scope}
\begin{scope}[shift={(6.2,0.12)},scale=1]
\coordinate (c0) at (0.000,0.000);
\coordinate (c1) at (0.000,0.420);
\coordinate (c2) at (-0.364,-0.210);
\coordinate (c3) at (0.364,-0.210);
\coordinate (c4) at (-0.000,-1.150);
\coordinate (c5) at (0.996,0.575);
\coordinate (c6) at (-0.996,0.575);
\draw[gedge] (c0) -- (c1);
\draw[gedge] (c0) -- (c2);
\draw[gedge] (c0) -- (c3);
\draw[gedge] (c1) -- (c5);
\draw[gedge] (c1) -- (c6);
\draw[gedge] (c2) -- (c4);
\draw[gedge] (c2) -- (c6);
\draw[gedge] (c3) -- (c4);
\draw[gedge] (c3) -- (c5);
\draw[gedge] (c4) -- (c5);
\draw[gedge] (c4) -- (c6);
\draw[gedge] (c5) -- (c6);
\node[port] at (c0) {};
\node[port] at (c1) {};
\node[port] at (c2) {};
\node[port] at (c3) {};
\node[inner] at (c4) {};
\node[inner] at (c5) {};
\node[inner] at (c6) {};
\end{scope}
\begin{scope}[shift={(9.3,0.08)},scale=1]
\coordinate (d0) at (0.000,-0.050);
\coordinate (d1) at (0.000,-1.000);
\coordinate (d2) at (0.590,0.810);
\coordinate (d3) at (-0.590,0.810);
\coordinate (d4) at (-0.360,0.300);
\coordinate (d5) at (0.360,0.300);
\coordinate (d6) at (-0.950,-0.310);
\coordinate (d7) at (0.950,-0.310);
\coordinate (d8) at (0.000,-0.500);
\draw[gedge] (d0) -- (d4);
\draw[gedge] (d0) -- (d5);
\draw[gedge] (d0) -- (d8);
\draw[gedge] (d1) -- (d6);
\draw[gedge] (d1) -- (d7);
\draw[gedge] (d1) -- (d8);
\draw[gedge] (d2) -- (d3);
\draw[gedge] (d2) -- (d5);
\draw[gedge] (d2) -- (d7);
\draw[gedge] (d3) -- (d4);
\draw[gedge] (d3) -- (d6);
\draw[gedge] (d4) -- (d5);
\draw[gedge] (d4) -- (d6);
\draw[gedge] (d5) -- (d7);
\draw[gedge] (d6) -- (d8);
\draw[gedge] (d7) -- (d8);
\node[port] at (d0) {};
\node[port] at (d1) {};
\node[port] at (d2) {};
\node[port] at (d3) {};
\node[inner] at (d4) {};
\node[inner] at (d5) {};
\node[inner] at (d6) {};
\node[inner] at (d7) {};
\node[inner] at (d8) {};
\end{scope}
\begin{scope}[shift={(12.4,0.12)},scale=1]
\coordinate (e0) at (0.000,-0.780);
\coordinate (e1) at (-0.950,-0.780);
\coordinate (e2) at (0.950,-0.780);
\coordinate (e3) at (0.000,-1.300);
\coordinate (e4) at (0.000,0.180);
\coordinate (e5) at (0.850,1.050);
\coordinate (e6) at (-0.850,1.050);
\coordinate (e7) at (0.000,0.720);
\coordinate (e8) at (0.000,-0.300);
\draw[gedge] (e0) -- (e3);
\draw[gedge] (e0) .. controls +(0.62,0.28) and +(0.55,-0.62) .. (e7);
\draw[gedge] (e0) -- (e8);
\draw[gedge] (e1) -- (e3);
\draw[gedge] (e1) -- (e6);
\draw[gedge] (e1) -- (e8);
\draw[gedge] (e2) -- (e3);
\draw[gedge] (e2) -- (e5);
\draw[gedge] (e2) -- (e8);
\draw[gedge] (e4) -- (e5);
\draw[gedge] (e4) -- (e6);
\draw[gedge] (e4) -- (e7);
\draw[gedge] (e4) -- (e8);
\draw[gedge] (e5) -- (e6);
\draw[gedge] (e5) -- (e7);
\draw[gedge] (e6) -- (e7);
\node[port] at (e0) {};
\node[port] at (e1) {};
\node[port] at (e2) {};
\node[port] at (e3) {};
\node[inner] at (e4) {};
\node[inner] at (e5) {};
\node[inner] at (e6) {};
\node[inner] at (e7) {};
\node[inner] at (e8) {};
\end{scope}
\node[lab] at (0,-1.6) {$K_4$};
\node[lab] at (3.1,-1.6) {$K_{4,4}-v$};
\node[lab] at (6.2,-1.6) {$H_{4,1}$};
\node[lab] at (9.3,-1.6) {$H_{4,2}$};
\node[lab] at (12.4,-1.6) {$H_{4,3}$};
\end{tikzpicture}
\captionsetup{font=small}
\caption{Certified covers for $4\le d\le 7$. Each row lists a gadget $H$ and the intervals $[a,b]$ (black bars) certified by $(H,q)$, with each $q$ marked by a white dot; the hatched bar is $(2\sqrt{d-1},d)$. Here $C_n(s_1,\dots,s_k)$ is the circulant graph on $\mathbb{Z}_n$ with connection set $\{\pm s_1,\dots,\pm s_k\}$, and $X-v$ is $X$ with one vertex deleted. Bottom: the five gadgets for $d=4$, with ports drawn solid.}
\label{fig:covers-d-4-7}
\end{figure}